\documentclass[10pt,a4paper]{amsart}
\usepackage{amsmath,amssymb,amsthm,mathtools}
\usepackage{tikz-cd}
\usepackage[UKenglish]{babel}
\usepackage[T1]{fontenc}
\usepackage{lmodern}
\usepackage[hidelinks]{hyperref}
\newtheorem{introtheorem}{Theorem}

\newtheorem{theorem}{Theorem}[section]
\newtheorem{proposition}[theorem]{Proposition}
\newtheorem{lemma}[theorem]{Lemma}

\newtheorem{corollary}[theorem]{Corollary}
\theoremstyle{definition}
\newtheorem*{introdef}{Definition}
\newtheorem{definition}[theorem]{Definition}
\newtheorem{notation}[theorem]{Notation}
\newtheorem{example}[theorem]{Example}
\theoremstyle{remark}
\newtheorem{remark}[theorem]{Remark}

\DeclareMathOperator{\Spec}{Spec}
\DeclareMathOperator{\Frac}{Frac}
\DeclareMathOperator{\Gal}{Gal}

\DeclareMathOperator{\Fix}{Fix}
\DeclareMathOperator{\Irr}{Irr}
\DeclareMathOperator{\Nor}{Nor}
\DeclareMathOperator{\trdeg}{trdeg}
\DeclareMathOperator{\Bl}{Bl}
\newcommand{\FF}{\mathbb F}
\renewcommand{\AA}{\mathbb A}
\newcommand{\PP}{\mathbb P}
\newcommand{\ZZ}{\mathbb Z}
\newcommand{\kk}{\overline k}
\newcommand{\kh}{\widehat k}
\newcommand{\Kh}{\widehat K}
\newcommand{\Lh}{\widehat L}
\newcommand{\Yn}{\widetilde Y}
\newcommand{\Frob}{\operatorname{Frob}}
\newcommand{\perf}{\mathrm{perf}}
\newcommand{\sm}{\smallsetminus}
\newcommand{\muThree}{\mu_3}
\newcommand{\DEC}[1]{(\mathrm{DEC})_{#1}}
\title{Difference exceptional covers}
\author{Rachael King}
\address{School of Mathematical Sciences, Queen Mary University of London, London E1 4NS, United Kingdom}
\email{rachael.king27@gmail.com}
\author{Ivan Toma\v{s}i\'c}
\address{School of Mathematical Sciences, Queen Mary University of London, London E1 4NS, United Kingdom}
\email{i.tomasic@qmul.ac.uk}
\date{}
\begin{document}
\begin{abstract}
A morphism of difference schemes over a finite field is difference exceptional if, for infinitely many positive powers of Frobenius, it induces a bijection on difference points over the algebraic closure equipped with that power. Under suitable hypotheses, we prove that this holds precisely when, for some such power, the diagonal is the only geometric irreducible component of the kernel pair fixed by the induced difference operator. We use this criterion to construct families of permutation polynomials from difference exceptional morphisms by specialising the difference operator to powers of Frobenius. We recover two classical families of permutation trinomials
and obtain two apparently new families over cubic extensions, a parametrised family of quadrinomials and a family of pentanomials in characteristic five.
\end{abstract}
\maketitle

\section*{Introduction}

We generalise the notion of exceptional polynomials and exceptional covers of varieties to the context of difference algebraic geometry, and prove a difference exceptionality criterion for suitable morphisms of difference schemes that contains the classical exceptionality criterion as a trivial special case. We demonstrate that our theory is not only interesting in the difference framework by developing a novel technique for identifying families of ordinary permutation polynomials over finite fields by using the difference exceptionality criterion. 

\subsection*{Exceptional polynomials}
Let $k=\FF_q$ be a finite field of characteristic $p$, with algebraic closure $\kk$, and put $\Frob_q(u)=u^q$. A polynomial $P\in k[T]$ is a \emph{permutation polynomial} over $k$ if it induces a bijection of $k$. Betti, Mathieu and Hermite used polynomials to represent permutations \cite{ZieveFamilies}. Hermite and Dickson developed the general theory \cite[Chapter~7]{LidlNiederreiter}.
\begin{introdef}
A polynomial $P\in k[T]$ is \emph{exceptional} over $k$ if it permutes $\FF_{q^m}$ for infinitely many $m\geq1$. 
\end{introdef}
The classical exceptionality criterion \cite[Theorem~8.4.4]{Zieve} states that a nonconstant polynomial $P$ is exceptional if and only if every absolutely irreducible factor of $P(x)-P(y)$ in $k[x,y]$ is a scalar multiple of $x-y$.

Every exceptional polynomial permutes $k$. Indeed, whenever $P$ permutes a finite extension of $k$, it permutes every intermediate field, since it restricts to an injection of that field into itself.

MacCluer \cite{MacCluer} proved the conjecture of Davenport and Lewis \cite{DavenportLewis} that for a fixed nonconstant polynomial in $\ZZ[T]$ and all sufficiently large primes $p$, the factor condition modulo $p$ implies bijectivity on $\FF_p$. Williams \cite{Williams} proved this implication over finite fields of sufficiently large characteristic relative to the degree. Cohen \cite[Theorem~5]{CohenDistribution} established it over arbitrary finite fields.

The notion of exceptional polynomials can be generalised to covers. 

\begin{introdef}
A morphism $f:Y\to X$ of $k$-varieties is \emph{exceptional} if $Y(\FF_{q^m})\to X(\FF_{q^m})$ is bijective for infinitely many $m$. 
\end{introdef}

Write $R_f=Y\times_XY$ for its \emph{kernel pair} and $\Delta_Y$ for the diagonal. 
The Frobenius $\Frob_q$ acts on the set $\Irr((R_f)_{\kk})$ of geometric irreducible components, and a component is fixed if and only if it is defined over $k$. 

\begin{introtheorem}[Classical exceptionality criterion]
\leavevmode\label{thm:intro-classical}Let $f:Y\to X$ be a finite dominant generically \'etale morphism of normal geometrically integral $k$-varieties. Then
\[
 f\text{ is exceptional}
 \quad\Longleftrightarrow\quad
 \Irr\bigl((R_f)_{\kk}\bigr)^{\Frob_q}=\{\Delta_{Y_{\kk}}\}.
\]
In this case $Y(k)\to X(k)$ is bijective.
\end{introtheorem}
For a nonconstant polynomial $P:\AA^1_k\to\AA^1_k$ the kernel pair is given by $P(x)=P(y)$. Thus Theorem~\ref{thm:intro-classical} gives the polynomial criterion when $P'\ne0$. In general write $P=Q^{p^r}$ with $Q'\ne0$. The reduced kernel pairs coincide, and raising to the $p^r$-th power permutes every finite extension of $k$.

Fried \cite{FriedMacCluer} treated the case $X=Y=\AA^n_k$. The general bijectivity theorem is due to Lenstra, and its first published proof appears in Guralnick--Tucker--Zieve \cite[Proposition~4.4]{GuralnickTuckerZieve}. 

A key fact used in the proof of the converse is that a nondiagonal geometric component defined over $k$ has points off the diagonal over every sufficiently large extension by Lang--Weil \cite{LangWeil}.

\subsection*{Difference algebra}
Ritt initiated difference algebra in the 1930s through his study of systems of algebraic difference equations \cite{RittDoob,RittRaudenbush}. The subject concerns algebraic structures equipped with an endomorphism $\sigma$, called the \emph{difference operator}. The prototype is the shift $f(x)\mapsto f(x+1)$ of the calculus of finite differences. In the 1950s Cohn developed the theory of difference field extensions \cite{CohnExtensions,CohnFinitelyGenerated}. Babbitt \cite{Babbitt} investigated the compatibility of such extensions and established his decomposition theorem. Cohn \cite{Cohn} gave the first systematic account of difference algebra. For a more recent treatment see Levin \cite{Levin}.

Model-theoretic interest in difference fields emerged around 1990 with the work of van den Dries, Macintyre and Wood on the model companion of the theory of difference fields, now known as $\mathrm{ACFA}$ \cite{Macintyre,ChatzidakisSurvey}. Its models are the existentially closed difference fields. Chatzidakis and Hrushovski \cite{ChatzidakisHrushovski} subsequently developed its geometric model theory.

One of the original motivations was the question whether $\mathrm{ACFA}$ is the asymptotic first-order theory of the difference fields $(\overline{\FF}_q,\Frob_q)$ as $q$ tends to infinity through prime powers \cite[pp.~16--17]{MacintyreHistory}. Hrushovski \cite[Theorem~1.4]{Hrushovski} proved this result, which Macintyre independently announced.
Hrushovski's proof rests on a generalisation of the Lang--Weil estimates \cite{LangWeil} to difference algebraic geometry.

In this paper we fix $k=\FF_q$ and vary $m\geq1$, writing
\[
                 \kk_m=(\kk,\Frob_q^m).
\]
We use Hrushovski's estimate for $\kk_m$-points as one uses the Lang--Weil estimates in the classical exceptionality criterion.

This model-theoretic approach has found notable applications elsewhere, famously in a new proof of the Manin--Mumford conjecture \cite{HrushovskiMM}. 

Recently, the second author developed finer aspects 
of difference algebraic geometry through a topos-theoretic perspective \cite{TomasicTopos}. We use the simplified framework of Section~\ref{s:diff-geom}.

\subsection*{Difference exceptional morphisms}

We endow $k$ with the identity operator. The \emph{level-$m$ points} of a difference $k$-scheme $(X,\sigma_X)$ are
\[
 X_m=X(\kk_m)=\{x\in X(\kk):\sigma_X(x)=\Frob_q^m(x)\}.
\]
For $\sigma_X=\operatorname{id}_X$ this gives $X(\FF_{q^m})$. 

\begin{introdef}
A morphism $f:Y\to X$ of difference $k$-schemes  is \emph{difference exceptional} if the induced map $f_m:Y_m\to X_m$ is bijective for infinitely many $m$. 
\end{introdef}

Our study of these morphisms builds on the second author's work on Galois covers of difference schemes \cite{TomasicChebotarev,TomasicStratification} and his discussions with Michael Zieve that started in 2013. 

The main result of this paper is the following difference exceptionality criterion (DEC), which develops the criterion of the first author's thesis \cite[Theorem~6.1.2 and Corollary~6.1.3]{King} in the setting of non-affine difference schemes.

Given a suitable morphism of difference schemes $f : Y \to X$, the criterion is
formulated in terms of geometric irreducible components of the kernel pair $$R_f=Y\times_XY$$ of
$f$. More precisely, under the hypotheses below, for each difference field $\kk_m$, the set
of irreducible components of the difference base change $(R_f)_{\kk_m}$
is a difference set,
and we consider its $\sigma$-fixed points.
For $\sigma$-separability see \eqref{eq:sigma-separable}, and for finite $\sigma$-type and total dimension see Definition~\ref{def:dimension-and-type}.

\begin{introtheorem}[Difference exceptionality criterion]\label{thm:intro-DEC}
Let $f:Y\to X$ be a dominant generically \'etale, $\sigma$-separable morphism of normal geometrically integral difference $k$-schemes, quasi-compact and separated over $k$. Suppose that $Y$ is of finite $\sigma$-type and finite total dimension, and that $f$ is either finite or a quasi-finite endomorphism. Then
\[
 f\text{ is difference exceptional}
 \ \Longleftrightarrow\
 \Irr\bigl((R_f)_{\kk_m}\bigr)^\sigma=\{\Delta_{Y_{\kk}}\}
 \ \text{for some }m\geq1.
\]
For every sufficiently large $m$, the map $f_m$ is bijective if and only if the displayed component condition holds at $m$.
\end{introtheorem}

Theorem~\ref{thm:intro-DEC} follows from Corollaries~\ref{cor:qf-DEC} and~\ref{cor:geometric-DEC}. In Section~\ref{s:normalisation} we normalise $X$ in the Galois closure of $k(Y)/k(X)$. Lemma~\ref{lem:components} identifies the geometric components of $R_f$ with orbits of the geometric Galois group on pairs of embeddings. The twisted orbit count of Proposition~\ref{prop:difference-orbits} then gives the fibre criterion, Theorem~\ref{thm:fibre-DEC}.
The twisted Lang--Weil estimate of Shuddhodan and Varshavsky \cite{ShuddhodanVarshavsky} (Theorem~\ref{thm:specialization}) yields Corollary~\ref{cor:difference-specialization}. In the proof of Theorem~\ref{thm:DEC} we apply this corollary to obtain a point off the diagonal on each nondiagonal component at every sufficiently large level fixing it.

Theorem~\ref{thm:intro-classical} follows from Theorem~\ref{thm:intro-DEC} by endowing $X$ and $Y$ with the identity operators. Finite type implies finite $\sigma$-type and finite total dimension, and $\sigma$-separability is automatic. The map $f_m$ is the map on $\FF_{q^m}$-points and the level-$m$ operator fixes the same geometric components as $\Frob_q^m$. Since every component fixed by $\Frob_q$ is fixed by all its powers, the component condition holds for some $m$ if and only if it holds for $m=1$. By $\Frob_q$-equivariance, any bijective $f_m$ restricts to a bijection $Y(k)\to X(k)$ on fixed points.

\subsection*{Applications}
The main application of our result is based on the observation that a suitable difference exceptional morphism gives rise to a family of (ordinary) permutation polynomials by specialising the difference operator to powers of Frobenius. 

Testing that the difference morphism in question is exceptional through the difference exceptionality criterion reduces to a single test in difference algebraic geometry, which often translates into ordinary commutative algebra computations that can be done using computer algebra systems. This provides new effective proofs for known families of permutation polynomials, and a powerful method for searching and identifying new families of permutation polynomials. 
We illustrate this principle on a series of examples as follows. 

Fix a difference polynomial $F=G(x,\sigma x,\ldots,\sigma^r x)$ over $k=\FF_q$ and let $X$ be the affine difference $k$-scheme defined by
\[
                 \sigma^d(x^{q^e})=x,\qquad d\geq1,\quad e\geq0.
\]
The endomorphism $a\mapsto\sigma^d(a^{q^e})$ of $k[X]$ fixes $k$ and $x$ and commutes with $\sigma$, hence fixes $F$. Thus $x\mapsto F$ defines a difference endomorphism $f$ of $X$.

Substituting $\Frob_q^m$ for $\sigma$ gives $x^{q^{dm+e}}=x$. Thus $x$ identifies $X_m$ with $\FF_{q^{dm+e}}$ and $f_m$ with the map induced by
\[
                 F_m(U)=G(U,U^{q^m},\ldots,U^{q^{rm}}).
\]
We call $F$ \emph{difference exceptional on $X$} if $f$ is difference exceptional, that is, if $F_m$ permutes $\FF_{q^{dm+e}}$ for infinitely many $m$.

Under the hypotheses of Theorem~\ref{thm:DEC}, choose $n$ such that all geometric components of $R_f$ are defined over $\FF_{q^n}$. The action of $\sigma\otimes\Frob_q^m$ on these components depends only on $m\bmod n$. If the diagonal is the sole fixed component, Corollary~\ref{cor:geometric-fibre-DEC} gives injectivity throughout the residue class, hence bijectivity by finiteness of $X_m$. Otherwise collisions occur at every sufficiently large level in the class.

\smallskip
\noindent\emph{Trinomials.}
In Section~\ref{s:trinomial-covers}, we consider a difference scheme $X$ defined by the equation $\sigma^2(x^p)=x$ over $k=\FF_p$, giving
\[
 X_m\simeq\FF_{p^{2m+1}}.
\]
We recover the classical permutation trinomials \cite{Cohen,BallZieve} for all $m\geq1$ (Corollary~\ref{cor:trinomial-specialization}).
\[
 \begin{array}{clcl}
 p & F & & F_m:X_m\to X_m\\[2pt]
 2 & x(x+\sigma x+1)^2 & \longmapsto & U^{2^{m+1}+1}+U^3+U\\
 3 & x^3(\sigma x)^6+(\sigma x)^3-x & \longmapsto & U^{2\cdot3^{m+1}+3}+U^{3^{m+1}}-U.
 \end{array}
\]

\noindent\emph{Cubic extensions.}
For $X$ given by $\sigma^3x=x$ the following specialisations permute $X_m\simeq\FF_{q^{3m}}$ precisely for odd $m$.

\begin{enumerate}
\item For odd $q\equiv2\pmod3$ and $t\in k\sm\{0,-1\}$ we obtain the quadrinomials of Example~\ref{ex:parameter-quadrinomial},
\[
 \begin{aligned}
 F_t(x) &=(x+t\sigma x)^3-(1+t^3)(\sigma x)^3,\\
 P_{q^m,t}(U)&=U^3+3tU^{q^m+2}+3t^2U^{2q^m+1}-U^{3q^m}.
 \end{aligned}
\]
For $q=5$, reversal of the operator at $t=3$ gives the family of Corollary~\ref{ex:cubic-quadrinomial},
\[
 P_{5^m}(U)=U^3-2U^{5^m+2}+U^{2\cdot5^m+1}-U^{3\cdot5^m}.
\]
\item For $q=5$ we obtain the pentanomials of Example~\ref{ex:cubic-pentanomial},
\[
 \begin{aligned}
 F(x) &=x^3-x^2\sigma x-(\sigma x)^3+x^2\sigma^2x+2(\sigma x)(\sigma^2x)^2,\\
 T_{5^m}(U)&=U^3-U^{5^m+2}-U^{3\cdot5^m}+U^{5^{2m}+2}+2U^{2\cdot5^{2m}+5^m}.
 \end{aligned}
\]
\end{enumerate}
To our knowledge, the families $P_{q^m,t}$ and $T_{5^m}$ have not previously been recorded in the stated ranges.

\subsection*{Acknowledgements}
Rachael King's doctoral research was funded by the Engineering and Physical Sciences Research Council (EPSRC). We thank Michael Fried for serving as external examiner at her PhD viva. We are grateful to Michael Zieve for his continued support and for  many valuable discussions with the second author.

\section{Difference schemes and Frobenius points}\label{s:diff-geom}

\subsection{Difference algebra}\label{s:difference-algebra}

\begin{definition}\label{def:difference-actions}
\begin{enumerate}
\item A \emph{difference set} $(S,\sigma_S)$ is a set with a self-map. A morphism $f:(S,\sigma_S)\to(T,\sigma_T)$ is a map satisfying $f\sigma_S=\sigma_T f$.
\item A \emph{difference group} $(G,\theta)$ is a group with an endomorphism. Morphisms are group homomorphisms commuting with the operators. 
\item A \emph{difference subgroup} of $(G,\theta)$ is a subgroup $H\leq G$ with $\theta(H)\subseteq H$.
\item A right \emph{difference $(G,\theta)$-set} is a difference set $(S,\sigma)$ with a right action of $G$ satisfying $\sigma(sg)=\sigma(s)\theta(g)$ for $s\in S$ and $g\in G$. 
\end{enumerate}
A difference set or a group is \emph{inversive} if its operator is invertible.
\end{definition}

\begin{notation}\label{not:fixed-points}
For a difference set $(S,\sigma)$ we write
\[
 \Fix(S,\sigma)=S^\sigma=\{s\in S:\sigma(s)=s\}.
\]
\end{notation}

\begin{remark}[Quotients of difference group actions]\label{rem:difference-quotients}
Let $(S,\sigma)$ be a right difference $(G,\theta)$-set. Since $\sigma(sG)=\sigma(s)\theta(G)\subseteq\sigma(s)G$, the orbit set $S/G$ carries the operator $\bar\sigma(sG)=\sigma(s)G$. Every morphism of difference sets from $S$ constant on $G$-orbits factors uniquely through the projection $S\to S/G$.

If $\sigma$ is bijective and $\theta$ is surjective, then $\sigma$ maps each orbit onto an orbit, so $(S/G,\bar\sigma)$ is inversive. In particular this holds when both $(S,\sigma)$ and $(G,\theta)$ are inversive.
\end{remark}

\begin{definition}\label{def:difference-algebras}
\begin{enumerate}
\item A \emph{difference ring} $(A,\sigma_A)$ is a commutative ring with an endomorphism. Morphisms of difference rings are ring homomorphisms that commute with the difference operators. 
\item A difference ring $(A,\sigma_A)$ is a \emph{difference domain} if $A$ is a domain and $\sigma_A$ is injective, and a \emph{difference field} if $A$ is a field.
\item A \emph{difference algebra} over a difference field $(K,\sigma_K)$ is a difference ring $(A,\sigma_A)$ with a morphism $(K,\sigma_K)\to(A,\sigma_A)$. 
\end{enumerate}
A difference ring or an algebra or a field is \emph{inversive} if its operator is invertible. 
\end{definition}

\begin{definition}
The \emph{difference polynomial ring} $K\{T_1,\ldots,T_r\}$ is the polynomial ring over $K$ in the indeterminates $\sigma^jT_i$ for $j\geq0$. Its operator extends $\sigma_K$ and sends $\sigma^jT_i$ to $\sigma^{j+1}T_i$. A polynomial has order at most $n$ if it involves only transforms with $j\leq n$.
\end{definition}

\begin{definition}
A difference $(K,\sigma_K)$-algebra $(A,\sigma_A)$ is of \emph{finite $\sigma$-type} if, for some $a_1,\ldots,a_r\in A$,
\[
 A=K[\sigma_A^j(a_i):1\leq i\leq r,\ j\geq0].
\]

\end{definition}

\begin{definition}\label{def:difference-ideals}
A \emph{difference ideal} of $(A,\sigma)$ is an ideal $I$ with $\sigma(I)\subseteq I$. For $E\subseteq A$ the difference ideal generated by $E$ is $[E]=(\sigma^j e:e\in E,\ j\geq0)$. A difference ideal $I$ is
\begin{enumerate}
\item \emph{reflexive} if $\sigma(a)\in I$ implies $a\in I$,
\item \emph{perfect} if $\prod_{\nu=1}^s\sigma^{j_\nu}(a)\in I$ implies $a\in I$ for all $s\geq1$ and $j_\nu\geq0$.
\end{enumerate}
\end{definition}

\begin{remark}
A difference ideal $I$ is prime and reflexive precisely when $A/I$ is a difference domain. Every such ideal is perfect.
\end{remark}

\subsection{Difference algebraic geometry}\label{s:difference-geometry}

Let $(K,\sigma_K)$ be a difference field. We work with quasi-compact separated schemes. 

\begin{definition}\label{def:difference-scheme}
A \emph{difference scheme} $(X,\sigma_X)$ is a scheme with an endomorphism. A morphism $f:(Y,\sigma_Y)\to(X,\sigma_X)$ is a scheme morphism satisfying $f\sigma_Y=\sigma_X f$. 
\end{definition}
\begin{definition}
An \emph{open difference subscheme} of $(X,\sigma_X)$ is a quasi-compact open subscheme $U\subseteq X$ such that $\sigma_X(U)\subseteq U$, endowed with the restricted operator.
\end{definition}

\begin{definition}
The spectrum of a difference ring $(A,\sigma_A)$ is
\[
 \Spec(A,\sigma_A)=(\Spec A,\Spec(\sigma_A)).
\]
A difference scheme is \emph{affine} if it is isomorphic to such a spectrum. 
\end{definition}
\begin{remark}[Affine difference scheme defined by difference polynomials]
For $T=(T_1,\ldots,T_r)$ and a set of difference polynomials $E\subseteq K\{T\}$, the equations $e=0$ for $e\in E$ define the affine difference scheme $\Spec(K\{T\}/[E],\sigma)$.
\end{remark}

\begin{remark}
Fibre products of difference schemes are the fibre products of the underlying schemes with the induced operator.
\end{remark}

\begin{definition}
\begin{enumerate}
\item A difference scheme over $(K,\sigma_K)$ is a difference scheme with a morphism to $\Spec(K,\sigma_K)$. Morphisms over $(K,\sigma_K)$ commute with the structure maps.
\item
Let $X$ be a difference scheme over $(K,\sigma_K)$ and $(L,\sigma_L)$ an extension of this difference field. Write $X_{(L,\sigma_L)}$ for the base change $$(X,\sigma_X)\times_{\Spec(K,\sigma_K)}\Spec(L,\sigma_L)$$ with the induced operator. 
Thus
\[
 \Spec(A,\sigma_A)_{(L,\sigma_L)}
       =\Spec(A\otimes_K L,\sigma_A\otimes\sigma_L).
\]
\item
The \emph{difference points} of a $(K,\sigma_K)$-scheme $X$ with values in  $(L,\sigma_L)$ are
\[
 X(L,\sigma_L)=\{x\in X(L):\sigma_X\circ x=x\circ\Spec(\sigma_L)\},
\]
where $X(L)$ is taken over the given embedding $K\hookrightarrow L$. In the affine case these points correspond to the morphisms $A\to L$ of difference $K$-algebras.
\end{enumerate}
\end{definition}

\begin{definition}\label{def:integral-difference-scheme}
A difference scheme $X$ is \emph{integral} if the underlying scheme is integral and $\sigma_X$ is dominant. We call such an $X$ \emph{normal} or \emph{geometrically integral} if the underlying scheme has the relevant property.
\end{definition}

\begin{definition}
A difference morphism is \emph{dominant}, \emph{finite}, \emph{quasi-finite}, \emph{\'etale} or \emph{generically \'etale} if the underlying morphism of schemes has the corresponding property.
\end{definition}

\begin{definition}\label{def:dimension-and-type}
Let $X$ be an integral difference scheme over $(K,\sigma_K)$ and write $\sigma$ for the induced operator on $K(X)$. 
\begin{enumerate}
\item For each nonempty affine open $U\subseteq X$, let
\[
 A_\sigma(U)=K[\sigma^j(a):a\in K[U],\ j\geq0]\subseteq K(X),
 \quad U_\sigma=\Spec(A_\sigma(U),\sigma).
\]

\item We say that $X$ is of \emph{finite $\sigma$-type} if $A_\sigma(U)$ is of finite $\sigma$-type over $(K,\sigma_K)$ for every nonempty affine open $U$ of the underlying scheme.
\item The \emph{total dimension} of $X$ is $\trdeg_K K(X)$.
\end{enumerate}
\end{definition}

\begin{remark}
An integral difference scheme $X$ of finite type over $(K,\sigma_K)$ is of finite $\sigma$-type. For $X=\Spec(A,\sigma)$ finite $\sigma$-type of $X$ is equivalent to that of $A$. Indeed $A_\sigma(X)=A$, and for each nonempty affine open $U$ the ring $K[U]$ is of finite type over $A$ since $U\hookrightarrow X$ is a quasi-compact open immersion.

Let $i:U_\sigma\to X$ be the composite $U_\sigma\to U\hookrightarrow X$. Since $\Frac A_\sigma(U)=K(X)$, both $\sigma_X i$ and $i\sigma_{U_\sigma}$ induce the embedding $\sigma:K(X)\hookrightarrow K(X)$. They agree by integrality of $U_\sigma$ and separatedness of $X$. Thus $i$ is a difference morphism. For every difference field extension $(L,\sigma_L)$ of $(K,\sigma_K)$ it induces a bijection
\begin{equation}\label{eq:affine-points}
 U_\sigma(L,\sigma_L)\xrightarrow{\sim}X(L,\sigma_L)\cap U(L).
\end{equation}
Indeed, the image $\xi$ of a point on the right is fixed by $\sigma_X$. Thus $A_\sigma(U)\subseteq\mathcal O_{X,\xi}$, and evaluation gives a lift, unique since $K[U]$ generates $A_\sigma(U)$ as a difference algebra.
\end{remark}

\subsection{Frobenius points}\label{s:frobenius-points}

Recall that $\kk_m=(\kk,\Frob_q^m)$ for $m\geq1$. The \emph{level-$m$ points} of a difference $k$-scheme $X$ are
\[
 X_m=X(\kk_m)=\{x\in X(\kk):\sigma_X(x)=\Frob_q^m(x)\}.
\]
If $\sigma_X$ is an automorphism, these are the fixed points of $\Frob_q^m\sigma_X^{-1}$ on $X(\kk)$.

Let $(\kh,\tau)$ be a finite difference field extension of $(k,\operatorname{id})$, so that $\tau$ is a power of $\Frob_q$. We take $\kk_m$-points and extend scalars via a specified embedding $(\kh,\tau)\hookrightarrow\kk_m$ of difference $k$-fields. For a $\kh$-variety $V$ put $V^\tau=V\times_{\Spec\kh,\Spec\tau}\Spec\kh$. The embedding identifies $(V^\tau)_{\kk}$ with the $q^m$-Frobenius twist of $V_{\kk}$. Write $\Gamma_m$ for the graph of the relative $q^m$-Frobenius $V_{\kk}\to(V^\tau)_{\kk}$.

\begin{theorem}[Geometric twisted Lang--Weil {\cite[Theorem~1.3(b)]{ShuddhodanVarshavsky}}]\label{thm:specialization}
Let $V$ be a geometrically integral quasi-projective $\kh$-variety of dimension $d$ and $C\subset V\times_{\kh}V^\tau$ a geometrically integral closed subvariety. Suppose both projections $c_1,c_2$ are dominant and $c_2$ is quasi-finite. For every sufficiently large $m$ and every embedding $(\kh,\tau)\hookrightarrow\kk_m$ of difference $k$-fields, the intersection $C_{\kk}\cap\Gamma_m$ is finite and
\[
 \#(C_{\kk}\cap\Gamma_m)(\kk)
 =\frac{\deg(c_1)}{\deg_{\mathrm{insep}}(c_2)}q^{md}
       +O_{V,C}\bigl(q^{m(d-1/2)}\bigr).
\]
In particular it is nonempty.
\end{theorem}

This is the fixed-correspondence case of Shuddhodan--Varshavsky's uniform estimate for Hrushovski's theorem \cite[Theorem~1.1]{Hrushovski}. For iterates of a fixed finite-field Frobenius, see also Varshavsky \cite[Theorem~0.1]{VarshavskyFrob} for nonemptiness and Shuddhodan \cite{ShuddhodanFrob} for the counting estimate.

\begin{corollary}[Frobenius points of a difference scheme]\label{cor:difference-specialization}
Let $X$ be a geometrically integral difference scheme over $(\kh,\tau)$ of finite $\sigma$-type and finite total dimension. For each nonempty Zariski open $U\subseteq X$ there is an integer $m_U$ such that, for every $m\geq m_U$ and every embedding $(\kh,\tau)\hookrightarrow\kk_m$ of difference $k$-fields, $X(\kk_m)$ is finite and has a point in $U$.
\end{corollary}
\begin{proof}
Cover $X$ by finitely many nonempty affine opens $V$. Each $V_\sigma$ has function field $\kh(X)$ and is geometrically integral, as $A_\sigma(V)\otimes_{\kh}\kk$ embeds in the domain $\kh(X)\otimes_{\kh}\kk$. Its generic point maps into $U$. By \eqref{eq:affine-points} it suffices to treat the affine case and take the maximum of the bounds.

Let $X=\Spec(A,\sigma)$ and write $A=\kh\{T_1,\ldots,T_r\}/I$, with $a_i$ the image of $T_i$. The reflexive prime $I$ is generated as a perfect difference ideal by a finite set $E$ \cite[Theorem~II]{CohnBasis}. Put $a=(a_1,\ldots,a_r)$, $A_j=\kh[a,\ldots,\sigma^j a]$ and $d=\trdeg_{\kh}\Frac A$. Choose $0\ne h\in A$ with $D_X(h)\subseteq U$. Since $A=\bigcup_j A_j$ and $d$ is finite, we may take $n\geq1$ bounding the orders in $E$ with $h\in A_{n-1}$ and $\dim A_{n-1}=\dim A_n=d$.

Put $V=\Spec A_{n-1}$ and $C=\Spec A_n$. The inclusion and $\sigma$ give the two projections of a closed immersion $C\hookrightarrow V\times_{\kh}V^\tau$. Both projections are dominant by injectivity, and both varieties are geometrically integral by geometric integrality of $A$. For each embedding $(\kh,\tau)\hookrightarrow\kk_m$, restriction to $A_n$ gives a bijection
\[
                 X(\kk_m)\xrightarrow{\ \sim\ }(C_{\kk}\cap\Gamma_m)(\kk).
\]
Indeed, with $\omega=\Frob_q^m$, the graph condition forces the successive tuples to be $u,\omega u,\ldots,\omega^n u$. Difference evaluation $T\mapsto u$ kills $E$ since these relations have order at most $n$ and vanish on $C$. Its kernel is reflexive prime, hence perfect, so it contains $I$. The resulting point of $X$ is unique since $a$ generates $A$ as a difference algebra.

Since $\dim C=\dim V$, the dominant map $c_2$ is generically finite. Choose a dense open $W\subseteq V^\tau$ over which $c_2$ is quasi-finite. Put
\[
 V_0=D_V(h)\cap W^{\tau^{-1}},\qquad C_0=C\cap(V_0\times V_0^\tau).
\]
Both projections of $C_0$ remain dominant and the second is quasi-finite. Theorem~\ref{thm:specialization} applied to this fixed pair gives a graph point for every sufficiently large $m$ and every embedding $(\kh,\tau)\hookrightarrow\kk_m$. Its first projection lies in $D_V(h)$, so the corresponding point of $X$ lies in $U$.

For each $i$ choose a nonzero polynomial relation $P_i$ over $\kh$ among $a_i,\ldots,\sigma^d a_i$. Then $u_i$ is a root of $P_i(T,T^{q^m},\ldots,T^{q^{md}})$. For $q^m$ exceeding all partial degrees, distinct monomials remain distinct by uniqueness of base-$q^m$ expansion. Hence only finitely many tuples $u$ occur.
\end{proof}

Taking $U=X$ gives the finiteness and nonemptiness assertions of Hrushovski's difference-algebraic formulation \cite[Theorem~1.1A]{Hrushovski} over a finite base field.

\section{Normalisation and difference Galois closure}\label{s:normalisation}

\subsection{Difference Galois closure}
A \emph{cover} is a dominant morphism of integral schemes inducing a finite extension of function fields. A \emph{difference cover} is a difference morphism whose underlying morphism is a cover. Throughout this section let $f:Y\to X$ be a difference cover of normal geometrically integral difference $k$-schemes. Put $K=k(X)$ and $L=k(Y)$. We assume that $L/K$ is separable and that $f$ is \emph{$\sigma$-separable} in the sense that
\begin{equation}\label{eq:sigma-separable}
                         L=K\sigma_L(L).
\end{equation}
Since $[\sigma_L(L):\sigma_K(K)]=[L:K]$, condition~\eqref{eq:sigma-separable} amounts to linear disjointness of $K$ and $\sigma_L(L)$ over $\sigma_K(K)$.

\begin{lemma}\label{lem:field-closure}
Let $M$ be the normal closure of $L/K$. Each lift $s:M\to M$ of $\sigma_L$ makes $\Gamma=\Gal(M/K)$ a finite inversive difference group, with operator $\theta_s$ determined by
\[
                     gs=s\theta_s(g)\qquad(g\in\Gamma).
\]
Such lifts exist. For each of them $M=Ks(M)$, $H=\Gal(M/L)$ is a difference subgroup, and the full set of lifts is $\Sigma_{M/L}=sH=Hs$. The automorphisms of $(M,s)$ over $(K,\sigma_K)$ form $\Fix(\Gamma,\theta_s)$.
\end{lemma}
\begin{proof}
Let $P$ be the minimal polynomial of a primitive element $\alpha$ of $L/K$. By \eqref{eq:sigma-separable}, $K(\sigma_L(\alpha))=L$, so its minimal polynomial over $K$ is $P^\sigma$, obtained by applying $\sigma_K$ to the coefficients. Any extension of $\sigma_L$ to an algebraic closure maps the roots of $P$ bijectively to those of $P^\sigma$. Both splitting fields over $K$ are $M$, so $s(M)\subset M$ and $Ks(M)=M$.

The field $s(M)$ is the splitting field of $P^\sigma$ over $\sigma_K(K)$, so every $g\in\Gamma$ preserves it. Therefore $\theta_s(g)=s^{-1}(g|_{s(M)})s$ belongs to $\Gamma$, with $\theta_s(H)\subset H$. The homomorphism $\theta_s$ is injective because $M=Ks(M)$, hence bijective. Every other lift has image $s(M)$ and equals $sh$ for a unique $h\in H$.
\end{proof}

For an algebraic extension $E/K$ write $\nu_E:\Nor_E(X)\to X$ for the normalisation of $X$ in $E$. Over a nonempty affine open $U=\Spec A$ it is the spectrum of the integral closure $\operatorname{ic}_A(E)$. These spectra glue by localisation \cite[Tag~0307]{Stacks}. Put
\begin{equation}\label{eq:normal-models}
 \Yn=\Nor_L(X),\qquad Z=\Nor_M(X),\qquad
 \widetilde B=\operatorname{ic}_A(L),\quad C=\operatorname{ic}_A(M).
\end{equation}
Thus $\Yn|_U=\Spec\widetilde B$ and $Z|_U=\Spec C$.

Let $g:T\to X$ be dominant with $T$ normal integral. Each embedding $\iota:E\hookrightarrow k(T)$ extending $g^*$ determines a unique lift of $g$ to $\Nor_E(X)$. Indeed, by normality,
\[
 \iota(\operatorname{ic}_A(E))\subseteq
 \bigcap_{t\in g^{-1}(U)}\mathcal O_{T,t}
 =\Gamma(g^{-1}(U),\mathcal O_T).
\]
The resulting maps agree on overlaps since they induce $\iota$ at the generic point.

Lifting $f$ and $\nu_M$ to $\Yn$ gives $j:Y\to\Yn$ and $Z\to\Yn$, respectively. The maps $Z\to\Yn\to X$ are integral. The embedding $\sigma_L$ lifts $\sigma_X\circ\nu_L$ to an operator on $\Yn$. Each $s\in\Sigma_{M/L}$ lifts $\sigma_X\circ\nu_M$ to an operator on $Z$. 

We call $Z\to X$, endowed with the set $\Sigma_{Z/\Yn}$ of these lifts, the \emph{difference Galois closure} of $\Yn\to X$. 

For each lift, uniqueness gives equivariance throughout the diagram
\[
\begin{tikzcd}[column sep=large]
  Y\arrow[r,"j"]\arrow[dr,"f"'] & \Yn\arrow[d,"\nu_L"]
                  & Z\arrow[l]\arrow[dl,"\nu_M"]\\
 & X &
\end{tikzcd}
\]

\begin{lemma}\label{lem:normal-open}
If $f:Y\to X$ is quasi-finite, $j:Y\to\Yn$ is an open immersion. If $f$ is finite, $j$ is an isomorphism.
\end{lemma}
\begin{proof}
For quasi-finite $f$, separatedness of $Y$ over $k$ makes $f$ separated. Since $X$ is quasi-compact and separated, Zariski's Main Theorem \cite[Tag~05K0]{Stacks} embeds $Y$ as an open subscheme of a finite $X$-scheme. Its reduced closure has function field $L$ and normalisation $\Yn$ by transitivity of integral closure. Normalisation restricts to an isomorphism over the normal open $Y$, giving $j$. For finite $f$ the scheme $Y$ is already the normalisation of $X$ in $L$.
\end{proof}

The normalisation hypothesis used below is that $j$ identifies $Y$ with an open difference subscheme of $\Yn$, written
\begin{equation*}\tag{N}\label{eq:normal-open}
                         j:Y\longrightarrow\Yn\quad\text{is an open immersion}.
\end{equation*}

\begin{lemma}[Integral quotients]\label{lem:integral-quotient}
Let a finite group $J$ act on a ring $R$. The quotient map $\Spec R\to\Spec R^J$ is integral and surjective. The geometric points of each fibre form one finite $J$-orbit. If $(J,\theta)$ is an inversive difference group and $g\sigma_R=\sigma_R\theta(g)$ for an operator $\sigma_R$ on $R$, then $R^J$ is a difference subring.
\end{lemma}
\begin{proof}
The last assertion follows from $g\sigma_R(r)=\sigma_R\theta(g)(r)=\sigma_R(r)$ for $r\in R^J$. For $r\in R$, the polynomial $\prod_{g\in J}(T-gr)$ gives integrality, hence surjectivity on spectra. Two disjoint orbits in a geometric fibre over an algebraically closed field $\Omega$ could be separated by $d=\sum r_i\otimes\lambda_i\in R\otimes_{R^J}\Omega$, with values zero and one. But
\[
                       \prod_{g\in J}\Bigl(\sum_i g(r_i)T_i\Bigr)
\]
has coefficients in $R^J$. Evaluation at $T_i=\lambda_i$ would give both values on the fibre, a contradiction.
\end{proof}

Let $\kh$ be the algebraic closure of $k$ in $M$. For each finite extension $k'/k$ in $\kh$, geometric integrality of $X$ gives $[k':k]=[Kk':K]\leq[M:K]$. Thus $\kh$ is finite. Fix a $k$-embedding $\kh\hookrightarrow\kk$. Since every finite extension of $\kh$ is Galois and $\kh$ is algebraically closed in $M$, the ring $M\otimes_{\kh}\kk$ is a domain. Geometric integrality of $Y$ gives $[L\kh:L]=[\kh:k]$, so $H\to\Gal(\kh/k)$ is surjective. Hence
\begin{equation}\label{eq:constant-lifts}
              \widehat\Sigma=\Sigma_{M/L}|_{\kh}=\Gal(\kh/k).
\end{equation}
A \emph{phase} is an element $\tau\in\widehat\Sigma$. Its \emph{compatible levels} are the $m$ for which this embedding is a morphism of difference fields $(\kh,\tau)\hookrightarrow\kk_m$, equivalently $\Frob_q^m|_{\kh}=\tau$, a residue class modulo $[\kh:k]$.
Put
\begin{equation}\label{eq:galois-groups}
 \Kh=K\kh,\quad\Lh=L\kh,\qquad
 G=\Gal(M/\Kh),\quad F=H\cap G,\quad S=F\backslash G.
\end{equation}
Over each nonempty affine open $U=\Spec A$ of $X$, the rings $A\otimes_k\kh$ and $\widetilde B\otimes_k\kh$ are normal by \'etale ascent \cite[Tag~033C]{Stacks} and are domains by the preceding degree equalities. They are integral over $A$, with fraction fields $\Kh$ and $\Lh$. Hence
\[
 C^G=\operatorname{ic}_A(\Kh)=A\otimes_k\kh,\qquad
 C^F=\operatorname{ic}_A(\Lh)=\widetilde B\otimes_k\kh.
\]
These identities commute with localisation and give
\begin{equation}\label{eq:quotients}
                         Z/G=X_{\kh},\qquad Z/F=\Yn_{\kh}.
\end{equation}
Write $p:Z\to\Yn_{\kh}$ for the quotient by $F$.

Fix $\tau\in\widehat\Sigma$ and give the scalar extensions the operators over $\tau$. Choose $s\in\Sigma_{M/L}$ restricting to $\tau$. Write $\theta=\theta_s$ and let $\sigma_Z$ denote the corresponding lift. Let $g\in G$ act on $Z$ by the automorphism with pullback $g^{-1}$. Restriction to $\kh$ gives $\theta(G)=G$, hence $\theta(F)=F$. Thus $p$ is equivariant, $\sigma_Zg=\theta(g)\sigma_Z$, and
\begin{equation}\label{eq:coset-operator}
                             \sigma(Fg)=F\theta(g)
\end{equation}
makes $(S,\sigma)$ a transitive right difference $(G,\theta)$-set. Write $\overline{\sigma\times\sigma}$ for the induced permutation of the diagonal $G$-orbits in $S\times S$.

\subsection{The Diagonal component condition}\label{s:diagonal-component}

For a morphism $f:Y\to X$ of difference $k$-schemes, the \emph{kernel pair} $$R_f=Y\times_XY$$ carries the operator induced by $\sigma_Y$ on both factors. For a self-map we also write $X\times_f X=R_f$.

Write $\Irr T$ for the irreducible components of a difference scheme $T$, with their reduced structures, and $\Irr(T)^\sigma$ for those whose generic points are fixed by $\sigma_T$. When $\sigma_T$ permutes the generic points, $\Irr T$ is thereby a difference set.

\begin{definition}\label{def:diagonal-component}
Let $(\Omega,\omega)$ be a difference field extension of $(k,\operatorname{id})$. The \emph{diagonal component condition} for $f$ over $(\Omega,\omega)$ is
\begin{equation*}\tag*{$\DEC{(\Omega,\omega)}$}\label{eq:DEC}
            \Irr\bigl((R_f)_{(\Omega,\omega)}\bigr)^\sigma=\{\Delta_{Y_\Omega}\}.
\end{equation*}
Here $\Delta_{Y_\Omega}$ carries its reduced structure.
\end{definition}

The operator on $(R_f)_{(\Omega,\omega)}$ is induced by $\sigma_{R_f}$ and $\Spec\omega$. In the affine case it acts on primes by inverse image under $\sigma_{R_f}^{\#}\otimes\omega$.

\begin{lemma}[Components as a difference set]\label{lem:components}
For the cover $f$ and phase $\tau$ fixed above, assume \eqref{eq:normal-open} and put $R=(R_f)_{(\kh,\tau)}$. There is an isomorphism of finite difference sets
\[
      (\Irr R,\sigma_R)\ \simeq \bigl((S\times S)/G,\overline{\sigma\times\sigma}\bigr).
\]
Here $\sigma_R$ acts on generic points, and the diagonal corresponds to the orbit $\{(t,t):t\in S\}$. Each reduced component $W$ dominates both factors and is geometrically integral over $\kh$. The $W_{\kk}$ are precisely the geometric components of the kernel pair. If the generic point of $W$ is fixed, $W$ is an integral difference scheme over $(\kh,\tau)$. On a finite \'etale restriction the components are disjoint.
\end{lemma}
\begin{proof}
Put $\widetilde R=\Yn_{\kh}\times_{X_{\kh}}\Yn_{\kh}$. For $g,h\in G$ the morphism
\[
 \gamma_{g,h}:Z\longrightarrow\widetilde R,\qquad z\longmapsto(p(gz),p(hz))
\]
is integral since $C$ is integral over $A\otimes_k\kh$. Its image is closed and irreducible. These images cover $\widetilde R$, since the entries of any geometric pair lift to a single $G$-orbit by Lemma~\ref{lem:integral-quotient}.

Over a geometric generic point of $X_{\kh}$, the fibre of $Z$ is a free transitive $G$-set since $M/\Kh$ is Galois. Choose a point $z$ in this fibre. Then $Fg\mapsto p(gz)$ identifies $S$ with the fibre of $\Yn_{\kh}$, the coset $Fg$ corresponding to the $\Kh$-embedding $g^{-1}|_{\Lh}:\Lh\hookrightarrow M$. The image of the geometric generic fibre of $Z$ under $\gamma_{g,h}$ is the orbit
\[
                  \{(Fgu,Fhu):u\in G\}\subseteq S\times S.
\]
Equal orbits give the same image by translation on $Z$, and distinct orbits give incomparable images. These images are therefore the components of $\widetilde R$, with equal entries giving the diagonal. Each dominates both factors, so its generic point lies in the open $R$ by \eqref{eq:normal-open}. Their intersections with $R$ are the components of $R$.

For each resulting component $W$ of $R$, pullback by $\gamma_{g,h}$ embeds $\kh(W)$ in $M$. Thus $W$ is geometrically integral since $M\otimes_{\kh}\kk$ is a domain. The $W_{\kk}$ cover $R_{\kk}$ and remain incomparable by surjectivity of $W_{\kk}\to W$.

The identity $\sigma_{\widetilde R}\gamma_{g,h}=\gamma_{\theta(g),\theta(h)}\sigma_Z$ gives the asserted permutation since $\sigma_Z$ is dominant. A fixed generic point gives a dominant endomorphism of its reduced closure. On a finite \'etale restriction the kernel pair is normal, being \'etale over the normal source, so its components are disjoint.
\end{proof}

\begin{remark}
By Lemma~\ref{lem:components}, $\DEC{(\kh,\tau)}$ holds precisely when the diagonal orbit is the sole fixed point of $(S\times S)/G$. For $m\geq1$ put $\tau_m=\Frob_q^m|_{\kh}$. Then
\begin{equation}\label{eq:DEC-base-change}
                    \DEC{(\kh,\tau_m)}\quad\Longleftrightarrow\quad\DEC{\kk_m}.
\end{equation}
Indeed, by Lemma~\ref{lem:components} each component $W$ over $\kh$ is geometrically integral and the $W_{\kk}$ are all the geometric components. The projection sends their generic points bijectively to those of the $W$ and takes diagonal to diagonal. It commutes with the operators since $\Frob_q^m|_{\kh}=\tau_m$, so this bijection identifies the fixed components.
\end{remark}

\section{The difference exceptionality criterion}

\begin{notation}
For a right difference $(G,\theta)$-set $(S,\sigma)$ and $g\in G$, write $\sigma_g:t\mapsto\sigma(t)g$ for the \emph{twist} of $\sigma$ by $g$.
\end{notation}

\begin{proposition}[Twisted orbit count]\label{prop:difference-orbits}
Let $(G,\theta)$ be a finite inversive difference group and $(S,\sigma)$ a finite inversive right difference $(G,\theta)$-set. Then
\[
 |\Fix(S/G,\bar\sigma)|
                  =\frac1{|G|}\sum_{g\in G}|\Fix(S,\sigma_g)|.
\]
If $S$ is transitive and the diagonal is the unique fixed orbit in $(S\times S)/G$, then $|\Fix(S,\sigma_g)|=1$ for every $g$. If also $I\leq G$ and $g^{-1}\theta(I)g=I$, then $(S/I,\overline{\sigma_g})$ has one fixed point.
\end{proposition}
\begin{proof}
A fixed orbit contributes $|G|$ pairs $(s,g)$ with $\sigma(s)g=s$, and a moving orbit contributes none. This proves the formula. Under the additional hypotheses, put $n_g=|\Fix(S,\sigma_g)|$. Applying the formula to $S$ and $S\times S$ gives
\[
              \sum_g n_g=|G|=\sum_g n_g^2,
              \qquad\sum_g(n_g-1)^2=0.
\]
For the quotient, a fixed $I$-orbit contributes $|I|$ pairs $(s,i)$ with $\sigma_g(s)i=s$. Hence
\begin{equation}\label{eq:stabilizer-average}
 |\Fix(S/I,\overline{\sigma_g})|
       =\frac1{|I|}\sum_{i\in I}|\Fix(S,\sigma_{gi})|=1.
\end{equation}
\end{proof}

Retain the hypotheses of Section~\ref{s:normalisation}, including \eqref{eq:normal-open}.

\begin{theorem}[Fibre criterion]\label{thm:fibre-DEC}
Let $\tau\in\widehat\Sigma$. If $f$ satisfies $\DEC{(\kh,\tau)}$, then $f_m:Y_m\to X_m$ is injective at every compatible level. It is bijective if $j:Y\to\Yn$ is an isomorphism.
\end{theorem}
\begin{proof}
Choose a lift $s$ of $\tau$. By Lemma~\ref{lem:components}, $\DEC{(\kh,\tau)}$ makes the diagonal the sole fixed $G$-orbit in $S\times S$. By transitivity of $S$, Proposition~\ref{prop:difference-orbits} gives $|\Fix(S,\sigma_g)|=1$ for every $g\in G$.

Fix $x\in X_m$ at a compatible level and put $\omega=\Frob_q^m$. Regard $x$ as a $\kk$-point of $X_{\kh}$ via $\kh\subseteq\kk$. By \eqref{eq:quotients} and Lemma~\ref{lem:integral-quotient}, $P=Z_x(\kk)$ is a transitive $G$-set and $(\Yn_{\kh})_x(\kk)=F\backslash P$. Since $\omega|_{\kh}=\tau$, the map
\[
 T:P\longrightarrow P,\qquad z\longmapsto\sigma_Z\circ z\circ\Spec(\omega^{-1})
\]
preserves the fibre by equivariance of $Z\to X_{\kh}$ and the identity $\sigma_{X_{\kh}}x=x\circ\Spec(\omega)$. As $T(gz)=\theta(g)T(z)$, its image is $G$-stable and $T$ is a permutation.

Choose $z\in P$ with stabiliser $I$ and write $T(z)=bz$, so $\theta(I)=bIb^{-1}$. The identification $S/I\to F\backslash P$, $FgI\mapsto Fgz$, carries $\overline{\sigma_b}$ to the induced fibre operator. Its fixed $I$-orbits are exactly the preimages of $x$ in $\Yn_m$. Even at a ramified fibre, where $I$ may be nontrivial, \eqref{eq:stabilizer-average} gives
\[
       |\Fix(S/I,\overline{\sigma_b})|
         =\frac1{|I|}\sum_{i\in I}|\Fix(S,\sigma_{bi})|=1.
\]
Restriction to the open $Y\subseteq\Yn$ gives injectivity, and $Y=\Yn$ gives bijectivity.

By Lemma~\ref{lem:field-closure}, any other lift of $\tau$ is $sh$ with $h\in F$. It replaces $\sigma$ by $\sigma_h$ on $S$ and $T$ by $h^{-1}T$ on $P$. Simultaneous right translation by $h$ preserves each $G$-orbit in $S\times S$, and the new fibre operator is induced by $(\sigma_h)_{h^{-1}b}=\sigma_b$.
\end{proof}

\begin{theorem}[DEC]\label{thm:DEC}
Let $f:Y\to X$ satisfy the hypotheses of Section~\ref{s:normalisation} and \eqref{eq:normal-open}. Suppose $Y$ is of finite $\sigma$-type and finite total dimension, and either $j:Y\to\Yn$ is an isomorphism or $f$ is an endomorphism. Then $f$ is difference exceptional if and only if $\DEC{(\kh,\tau)}$ holds for some $\tau\in\widehat\Sigma$.

In such a phase $f_m$ is injective at every compatible level and bijective if $j$ is an isomorphism or $Y_m$ is finite. In every other phase $f_m$ is noninjective at all sufficiently large compatible levels.
\end{theorem}
\begin{proof}
Fix a phase $\tau$. If $\DEC{(\kh,\tau)}$ holds, Theorem~\ref{thm:fibre-DEC} gives the assertion when $j$ is an isomorphism. For an endomorphism it gives injectivity, hence bijectivity whenever $Y_m$ is finite. Corollary~\ref{cor:difference-specialization} gives finiteness for all sufficiently large $m$.

Otherwise let $W$ be a fixed nondiagonal component of $(R_f)_{(\kh,\tau)}$. By Lemma~\ref{lem:components} it is geometrically integral with dominant operator and both projections $p_i$ dominate $Y_{\kh}$. For a nonempty affine open $V\subseteq Y$ put $W_0=W\cap(V\times_k V)_{\kh}$. This open is nonempty and is closed in $(V\times_k V)_{\kh}$ by separatedness of $X$. Hence
\[
 A_\sigma(W_0)=\kh[p_1^*A_\sigma(V),p_2^*A_\sigma(V)]\subseteq\kh(W),
\]
since the two copies of $k[V]$ generate $\kh[W_0]$ over $\kh$ and pullback commutes with the operators on function fields. Thus $(W_0)_\sigma$ is of finite $\sigma$-type and has finite total dimension since $\kh(W)\subseteq M$. It is geometrically integral since
\[
 A_\sigma(W_0)\otimes_{\kh}\kk\ \hookrightarrow\ \kh(W)\otimes_{\kh}\kk
\]
and the latter ring is a domain.

The inverse image of $W\sm\Delta_{Y_{\kh}}$ in $(W_0)_\sigma$ contains the generic point. At every compatible level the inclusion $(\kh,\tau)\hookrightarrow\kk_m$ is a difference field embedding. Corollary~\ref{cor:difference-specialization} and \eqref{eq:affine-points} therefore give, at every sufficiently large such level, a pair $(y_1,y_2)\in W(\kk_m)$ with $y_1\ne y_2$ and $f_m(y_1)=f_m(y_2)$.

The phases partition the levels into finitely many infinite residue classes, proving the equivalence.
\end{proof}

\begin{corollary}\label{cor:qf-DEC}
Let $f:Y\to X$ be a dominant generically \'etale, $\sigma$-separable morphism of normal geometrically integral difference $k$-schemes. The fibre criterion applies if $f$ is quasi-finite, with bijectivity in the finite case. If $Y$ is of finite $\sigma$-type and finite total dimension, DEC applies to finite $f$ and to quasi-finite endomorphisms.
\end{corollary}
\begin{proof}
Apply Lemma~\ref{lem:normal-open}.
\end{proof}

\begin{corollary}[Geometric fibre criterion]\label{cor:geometric-fibre-DEC}
Under the hypotheses of Theorem~\ref{thm:fibre-DEC}, if $\DEC{\kk_m}$ holds, then $f_m:Y_m\to X_m$ is injective. It is bijective if $j:Y\to\Yn$ is an isomorphism, in particular if $f$ is finite.
\end{corollary}
\begin{proof}
By \eqref{eq:DEC-base-change} the diagonal is the sole fixed component in phase $\tau_m$. Apply the fibre criterion at level $m$.
\end{proof}

\begin{corollary}[Geometric difference exceptionality criterion]\label{cor:geometric-DEC}
Under the hypotheses of Theorem~\ref{thm:DEC}, there exists $m_0$ such that for every $m\geq m_0$,
\[
          f_m:Y_m\to X_m\ \text{is bijective}
               \quad\Longleftrightarrow\quad \DEC{\kk_m}.
\]
Moreover, $f$ is difference exceptional if and only if $\DEC{\kk_m}$ holds for some $m\geq1$.
\end{corollary}
\begin{proof}
There are $[\kh:k]$ phases. Take a common bound for the finiteness of $Y_m$ and for the collisions in the phases failing the diagonal condition. Theorem~\ref{thm:DEC} and \eqref{eq:DEC-base-change} give the equivalence. Each phase occurs infinitely often.
\end{proof}

\section{Trinomial covers on the difference plane}\label{s:trinomial-covers}

\subsection{Passage of DEC to perfection}
For a $k$-algebra $A$, the perfection is $A^{\perf}=\varinjlim_{a\mapsto a^p}A$. Write $X^{\perf}$ for the perfection of a $k$-scheme $X$, given on affine opens by $(\Spec A)^{\perf}=\Spec A^{\perf}$.

\begin{lemma}\label{lem:perfection}
Let $h:Y\to X$ be a dominant quasi-finite generically \'etale morphism of normal geometrically integral $k$-varieties. Endow $Y^{\perf}$ and $X^{\perf}$ with dominant operators over $k$ making $f=h^{\perf}$ a difference morphism.
\begin{enumerate}
\item The extension of function fields induced by $f$ is separable of the same degree as that induced by $h$. Restriction identifies the Galois groups of their normal closures.
\item The morphism $f$ satisfies \eqref{eq:normal-open}. If $h$ is finite, $j$ is an isomorphism.
\item The projection $R_f=(R_h)^{\perf}\to R_h$ induces a bijection on geometric irreducible components carrying diagonal to diagonal.
\end{enumerate}
If $f$ is $\sigma$-separable, the geometric fibre criterion applies to $f$.
\end{lemma}
\begin{proof}
Put $K=k(X)$, $L=k(Y)$ and let $M$ be the normal closure of $L/K$. Then $L^{\perf}=LK^{\perf}$ and $M^{\perf}=MK^{\perf}$, since both composita are finite over a perfect field. Purely inseparable base change preserves the degree of $L/K$ and carries its normal closure to $M^{\perf}$ with the same Galois group.

Over each nonempty affine open $\Spec A\subseteq X$ we have
\begin{equation}\label{eq:perfect-normalization}
 \operatorname{ic}_{A^{\perf}}(L^{\perf})=\bigl(\operatorname{ic}_A(L)\bigr)^{\perf}.
\end{equation}
Indeed, raising a monic equation for an element of the left side to a sufficiently large $p$-power gives a monic equation over $A$ for a power lying in $L$. Conversely, every $p$-power root of an element of $\operatorname{ic}_A(L)$ is integral over $A$. Thus normalisation commutes with perfection. Applied to the identity morphisms, this also gives normality of $X^{\perf}$ and $Y^{\perf}$.

Perfection commutes with open restriction and fibre products, and the canonical projections are universal homeomorphisms \cite[Section~5]{BertapelleGonzalez}. Since $\kk$ is perfect, $(X^{\perf})_{\kk}=(X_{\kk})^{\perf}$ and likewise for $Y$ and $R_h$. This gives geometric integrality of both perfections and the assertion on components.

By the proof of Lemma~\ref{lem:normal-open}, $Y\to\Nor_L(X)$ is an open immersion, an isomorphism if $h$ is finite. Its perfection
\[
 j:Y^{\perf}\longrightarrow\Nor_{L^{\perf}}(X^{\perf})
\]
is equivariant by uniqueness of the lift of $\sigma_{X^{\perf}}\circ f$ inducing the operator on $L^{\perf}$. The last assertion follows from Corollary~\ref{cor:geometric-fibre-DEC}.
\end{proof}

\subsection{Examples}
Let $k=\FF_p$. Write $\mathcal X_p$ for the affine difference $k$-scheme with equation
\begin{equation}\label{eq:intended-base-equation}
                              \sigma^2(x^p)=x.
\end{equation}
Putting $y=\sigma x$ gives
\begin{equation}\label{eq:root-plane}
 \mathcal X_p=\Spec(\mathcal R_p,\sigma),\qquad
 \mathcal R_p=k[x,y]^{\perf},\qquad \sigma(x)=y,\quad \sigma(y)=x^{1/p}.
\end{equation}
Indeed, the even and odd transforms of $x$ are the successive $p$-power roots of $x$ and $y$. Thus $\mathcal X_p$ is normal and geometrically integral, of finite $\sigma$-type and total dimension two. Since $\sigma^2=\Frob_p^{-1}$, every $F\in\mathcal R_p$ defines a difference endomorphism $\psi$ by $x\mapsto F$, $y\mapsto\sigma F$. The function-field operator is an automorphism, so \eqref{eq:sigma-separable} holds for each cover.

For $m\geq1$ the equations $v=u^{p^m}$ and $v^{p^m}=u^{1/p}$ give
\begin{equation}\label{eq:root-plane-points}
 \iota_{p,m}:\FF_{p^{2m+1}}\xrightarrow{\sim}(\mathcal X_p)_m,\qquad
 u\longmapsto(u,u^{p^m}).
\end{equation}

In both examples $F,\sigma F\in k[x,y]$, so the underlying morphism of $\psi$ is the perfection of $h=(F,\sigma F):\AA^2_k\to\AA^2_k$. By Lemma~\ref{lem:perfection} we may compute the geometric components on $R_h$. Their permutation is induced by \eqref{eq:root-plane} on both factors of $R_\psi=(R_h)^{\perf}$. On components defined over $k$, $\sigma\otimes\Frob_p^m$ induces the same permutation as $\sigma$ for every $m$.

\begin{example}[Characteristic two]\label{ex:char2-trinomial}
The difference endomorphism $\psi_2$ of $\mathcal X_2$ given by
\begin{equation}\label{eq:char2-difference-map}
 x\longmapsto F=x(x+y+1)^2,\qquad y\longmapsto H=\sigma F=y(x+y^2+1)
\end{equation}
has separable generic degree nine. It satisfies $\DEC{\kk_m}$ and $\psi_{2,m}$ is a bijection
for every $m\geq1$.
\end{example}
\begin{proof}
The ordinary map $h=(F,H)$ is finite by the monic equations
\[
 (H+T^3+T)(H+T^3+T^2)^2+FT^3=0\quad(T=y),\qquad
 x^3+(y^2+1)x+F=0.
\]
The first polynomial is primitive and linear in $F$ over $k[H,T]$, hence irreducible, and monic of degree nine in $T$. Since $x=H/y+y^2+1$ and the Jacobian determinant is $(x+y+1)^2(x+y^2+1)\ne0$, $h$ has separable generic degree nine. By Lemma~\ref{lem:perfection} so does $\psi_2$, and $j$ is an isomorphism.

In $R_h$ put $u=x'-x$, $v=y'-y$ and write $P_1,P_2$ for the differences of $F,H$ at $(x+u,y+v)$ and $(x,y)$. Each geometric component dominates the first factor by Lemmas~\ref{lem:perfection} and~\ref{lem:components}. At a generic point with $v=0$, the equation $P_2=yu=0$ gives $u=0$, hence the diagonal. On $v\ne0$, elimination by $P_2=0$ gives
\begin{equation}\label{eq:binary-factorization}
 \begin{aligned}
 x&=N=y^2+1+u+v^2+y(u+v^2)/v,\\
 v^2P_1(N,y,u,v)&=S_1S_2,\\
 S_1&=u(y^2+vy+v^2)+v^2,\\
 S_2&=v^2(y^2+vy+u+1)+(u+v^2)^2.
 \end{aligned}
\end{equation}
The factor $S_1$ is primitive and linear in $u$. For $S_2$, the substitution $w=u/v^2+(y+1)/v$ gives $w^2+w=1+v^{-1}$. The simple pole at $v=0$ excludes a root in $\kk(y,v)$. Hence the closures $W_i$ of $S_i=0$ are the two nondiagonal geometric components, both defined over $k$.

On $R_{\psi_2}$ we have $\sigma u=v$ and $\sigma v=u^{1/2}$. Substituting $x=N$ gives
\[
                  (\sigma S_1)^2=(y^2+yv+v^2+1)S_2.
\]
Thus $\sigma$ sends the generic point of $W_2$ to a zero of $S_1$. Since it fixes the diagonal and permutes the other two generic points, it exchanges $W_1$ and $W_2$. At every level only the diagonal is fixed, and Corollary~\ref{cor:geometric-fibre-DEC} gives bijectivity since $j$ is an isomorphism.
\end{proof}

\begin{remark}
Put $A=\mathcal O_{\mathcal X_2,0}$, with maximal ideal $\mathfrak m$, and $M=((\psi_2)_*\mathcal O_{\mathcal X_2})_0$. The geometric points of $h^{-1}(0)$ are $(0,0),(0,1),(1,0)$. Since perfection kills nilpotents and $k$ is perfect,
\[
 \psi_2^{-1}(0)=(h^{-1}(0))^{\perf}\simeq\Spec(k^3),
 \qquad M/\mathfrak m M\simeq k^3.
\]
If $\psi_2$ were finite, $M$ would be a finite $A$-module. Nakayama's lemma would then give a surjection $A^3\twoheadrightarrow M$, contradicting $\operatorname{rank}_A M=9$. Since $j$ is an isomorphism, $\psi_2$ is integral. Hence $\psi_2$ is not even quasi-finite, as every integral morphism of finite type is finite.
\end{remark}

\begin{example}[Characteristic three]\label{ex:char3-trinomial}
The difference endomorphism $\psi_3$ of $\mathcal X_3$ given by
\begin{equation}\label{eq:char3-difference-map}
 x\longmapsto A=x^3y^6+y^3-x,\qquad y\longmapsto B=\sigma A=x^2y^3+x-y
\end{equation}
has cyclic Galois function-field extension of degree three. It satisfies $\DEC{\kk_m}$ and induces a bijection on $(\mathcal X_3)_m$ for every $m\geq1$.
\end{example}
\begin{proof}
The ordinary map $h=(A,B)$ has Jacobian determinant one, hence is \'etale, dominant and quasi-finite. Lemma~\ref{lem:perfection} gives \eqref{eq:normal-open} for $\psi_3$.

Put $U=B+y$ and $W=U^2+xy^3$. Direct calculation gives
\[
 U(W-1)=A+B^3,\qquad U(B^3-A)=W(W+1).
\]
Multiplying the second identity by $W-1$ and using the first gives
\begin{equation}\label{eq:ternary-cubic}
 W^3-W=(B^3+A)(B^3-A)=B^6-A^2.
\end{equation}
Since $y=(A+B^3)/(W-1)-B$ and $x=(W-U^2)/y^3$, we have $k(x,y)=k(A,B)(W)$. The cubic \eqref{eq:ternary-cubic} is monic over the integrally closed ring $k(B)[A]$. Any root $z$ in its fraction field would therefore be a nonconstant polynomial in $A$, giving $3\deg_A z=\deg_A(z^3-z)=2$. Thus the Artin--Schreier cubic is irreducible. Its Galois group consists of the translations $g_i(W)=W+i$, $i\in\FF_3$.

By Lemma~\ref{lem:perfection} the group is unchanged by perfection. As $\sigma W=B^2-W$, the maps $g_i\sigma$ and $\sigma g_{-i}$ agree on $k(A,B)^{\perf}$ and send $W$ to $B^2-W-i$. Since $\mathcal X_3$ is geometrically integral, the constant field is $k$. By Lemma~\ref{lem:components} the three geometric components are the closures of the generic graphs of the $g_i$, with operator $i\mapsto-i$ at every level. Thus only the diagonal is fixed. Corollary~\ref{cor:geometric-fibre-DEC} gives injectivity, hence bijectivity by \eqref{eq:root-plane-points}.
\end{proof}

\begin{corollary}[Frobenius specialization]\label{cor:trinomial-specialization}
For $m\geq1$ the classical trinomials
\[
 P_{2,m}(U)=U^{2^{m+1}+1}+U^3+U,\qquad
 P_{3,m}(U)=U^{2\cdot3^{m+1}+3}+U^{3^{m+1}}-U
\]
permute $\FF_{p^{2m+1}}$ for $p=2,3$, respectively
(\cite{Cohen}, \cite[Theorem~2, $a=1$]{BallZieve}). For each $p$ the following square commutes.
\begin{equation}\label{eq:intended-specialization-diagram}
\begin{tikzcd}[column sep=large]
 \FF_{p^{2m+1}}\arrow[r,"P_{p,m}"]\arrow[d,"\iota_{p,m}"',"\sim"]
       &\FF_{p^{2m+1}}\arrow[d,"\iota_{p,m}","\sim"']\\
 (\mathcal X_p)_m\arrow[r,"(\psi_p)_m"']&(\mathcal X_p)_m .
\end{tikzcd}
\end{equation}
\end{corollary}
\begin{proof}
At $(u,u^{p^m})$ the first coordinate of $\psi_p$ is $P_{p,m}(u)$ and the second is its $p^m$-th power. The square therefore identifies $P_{p,m}$ with the bijection $(\psi_p)_m$.
\end{proof}

\section{Geometrically cyclic triple covers}\label{s:cyclic-covers}

Assume $\operatorname{char}k>3$ and $q\equiv2\pmod3$. The cyclic affine difference space is
\begin{equation}\label{eq:cyclic-difference-space}
 \mathcal A=\Spec(k[x,y,z],\sigma),\qquad
 \sigma(x)=y,\quad\sigma(y)=z,\quad\sigma(z)=x.
\end{equation}
It is normal and geometrically integral, of finite $\sigma$-type and total dimension three, with difference generator $x$ and relation $\sigma^3x=x$. Write $\mathcal A_x,\mathcal A_a$ for the source and target copies with coordinates $(x,y,z)$ and $(a,b,c)$. Each $F_0\in k[x,y,z]$ defines a difference endomorphism
\begin{equation}\label{eq:cyclic-difference-map}
 \varphi=\varphi_{F_0}:\mathcal A_x\longrightarrow\mathcal A_a,\qquad
 \varphi^\#(a,b,c)=F=(F_0,F_1,F_2),\qquad F_i=\sigma^iF_0.
\end{equation}

Let $\zeta\in\kk$ be a primitive cube root of unity. Suppose that the $F_i$, $h\in k[x,y,z]$ and $B\in k[a,b,c]$ are homogeneous cubics satisfying
\begin{equation}\label{eq:cubic-identities}
 \sigma(h)=h\ne0,\qquad \sigma(B)=B,\qquad h^3=B(F).
\end{equation}

\subsection{The projective triple cover}
Write $\mathcal P_i=(P_i,\rho)$ for the projectivisation of $\mathcal A_i$ with cyclic rotation $\rho$, $i=x,a$. On both the affine and the projective spaces the level-$m$ points are the fixed points of $\gamma_m=\rho^{-1}\Frob_q^m$.

\begin{lemma}[Frobenius descent]\label{lem:frobenius-descent}
Let $m\geq1$ and $K=\FF_{q^m}$. The space $(\mathcal A_i)_m$ has dimension three over $K$ and projectivisation induces a bijection
\[
 \bigl((\mathcal A_i)_m\sm\{0\}\bigr)/K^\times
      \xrightarrow{\sim}(\mathcal P_i)_m,\qquad K^\times v\longmapsto[v].
\]
For every finite reduced $\rho$-stable subscheme $\mathcal D\subset\mathcal P_x$, the blow-up with its induced operator satisfies
\begin{equation}\label{eq:projective-point-comparison}
 \#(\Bl_{\mathcal D}\mathcal P_x)_m
       =\#(\mathcal P_x)_m+q^m\#\mathcal D_m.
\end{equation}
\end{lemma}
\begin{proof}
Choose a $K$-basis $(b_1,b_2,b_3)$ of $L=\FF_{q^{3m}}$. The $q^m$-Frobenius applied entrywise cycles the rows of the Moore matrix, giving
\[
 M=(b_j^{q^{mr}})_{0\leq r<3,\,1\leq j\leq3},\qquad
 M^{(q^m)}=\rho M,\qquad \gamma_m(Mv)=M\Frob_q^m(v).
\]
A relation among the rows gives a polynomial $\sum_{r=0}^2 c_r X^{q^{mr}}$ vanishing by $K$-linearity on $L$, so all $c_r$ vanish by the degree bound. Thus $M$ is invertible and identifies $K^3$ and $\PP^2(K)$ with $(\mathcal A_i)_m$ and $(\mathcal P_i)_m$, compatibly with projectivisation.

Since $M^{-1}\mathcal D_{\kk}$ is stable under $\Frob_q^m$, it descends to a subscheme $D'\subset\PP^2_K$ with $M(D'(K))=\mathcal D_m$. Put $T'=\Bl_{D'}\PP^2_K$ and $\mathcal T=(T,\rho_T)=\Bl_{\mathcal D}\mathcal P_x$. Blowing up commutes with field extension, so the isomorphism of pairs induced by $M$ lifts uniquely to an isomorphism $\widetilde M:T'_{\kk}\xrightarrow{\sim}T_{\kk}$ \cite[Tag~0806]{Stacks}. Its Frobenius conjugate $\widetilde M^{(q^m)}$ and $\rho_T\widetilde M$ both lift $M^{(q^m)}=\rho M$. By uniqueness, on geometric points
\[
 \rho_T^{-1}\Frob_q^m\widetilde M=\widetilde M\Frob_q^m.
\]
Taking fixed points gives $\widetilde M:T'(K)\xrightarrow{\sim}\mathcal T_m$. The blow-down is an isomorphism off $D'$. Each $b\in D'(K)$ is replaced by the $q^m+1$ points of $\PP(T_b\PP^2_K)(K)$, a gain of $q^m$ points.
\end{proof}

Assume that $B=0$ is smooth in $\PP^2$ and that
\[
 \mathcal B=\operatorname{Proj}k[x,y,z]/(F_0,F_1,F_2,h)
\]
is reduced of length six. Give $\mathcal B$ its induced difference structure.

\begin{proposition}[Projective comparison]\label{prop:cubic-presentation}
Homogeneity gives $[\varphi]:[v]\mapsto[F(v)]$. The ideal sheaf $\mathcal I$ of $\mathcal B$ is $\rho$-stable, so $\rho$ acts on
\[
 T=\Bl_{\mathcal B}P_x
   =\underline{\operatorname{Proj}}_{P_x}\Bigl(\bigoplus_{n\geq0}\mathcal I^n\Bigr)
\]
by a lift $\rho_T$. Write $\beta:\mathcal T=(T,\rho_T)\to\mathcal P_x$ for the blow-down map and $E$ for its exceptional divisor. Over $\kk$ one has $E_{\kk}=\sum_{j=1}^6 E_j$, where the $E_j$ are the six exceptional lines.
Let $\mathcal S=(S,\rho_S)$, where $S=\{w^3=B(a,b,c)\}\subset\PP^3$ is a cyclic cubic surface in the sense of \cite[\S3]{RybakovTrepalin} and $\rho_S(a:b:c:w)=(b:c:a:w)$. Write $\pi:\mathcal S\to\mathcal P_a$ for the projection to $(a:b:c)$.
The four cubics induce a difference isomorphism
\begin{equation}\label{eq:resolved-cubic}
 \theta:\mathcal T\xrightarrow{\sim}\mathcal S,
                  \qquad\theta\big|_{T\sm E}=[F_0:F_1:F_2:h]\circ\beta,
\end{equation}
and the following diagram commutes wherever $[\varphi]$ is defined.
\begin{equation}\label{eq:cubic-comparison}
\begin{tikzcd}[column sep=large]
 \mathcal T\arrow[r,"\theta","\sim"']\arrow[d,"\beta"']
       & \mathcal S\arrow[d,"\pi"]\\
 \mathcal P_x\arrow[r,dashed,"{[\varphi]}"'] & \mathcal P_a.
\end{tikzcd}
\end{equation}
\end{proposition}
\begin{proof}
Put $G=(F_0,F_1,F_2,h)$. Its entries generate $\mathcal I(3)$. Since $\mathcal I\mathcal O_T=\mathcal O_T(-E)$, their pullbacks divided by a local equation of $E$ generate $\mathcal L=\beta^*\mathcal O_{P_x}(3)(-E)$. They define $\theta:T\to S$ by $h^3=B(F)$. On the exceptional line over a geometric centre $u$, the divided sections restrict to the linear terms of $G$ in a local trivialisation of $\mathcal O_{P_x}(3)$. Thus on $\beta^{-1}(u)=\PP(T_uP_x)$,
\[
 \theta([v])=[dG_u(v)],\qquad \rho_T([v])=[d\rho_u(v)]\ \text{over }\rho(u).
\]
The linear terms span $\mathfrak m_u/\mathfrak m_u^2$ because the centre is reduced. Hence $\theta$ embeds each exceptional line as a line on $S$. Rotation cycles the first three sections and fixes the fourth, giving $\theta\rho_T=\rho_S\theta$.

The surface $S$ is smooth and geometrically integral by smoothness of the plane cubic and $\operatorname{char}k>3$. Since $\theta^*\mathcal O_S(1)=\mathcal L$ and $\mathcal L^2=9-6=3$, the image has dimension two and $\deg\theta=\mathcal L^2/\deg S=1$. By adjunction and the blow-up formula, $\theta^*\omega_S\simeq\mathcal L^{-1}\simeq\omega_T$. Thus $\det(d\theta)$ is a global function on $T$, generically nonzero by birationality and constant by projectivity and geometric integrality. Hence $\theta$ is proper and \'etale of degree one, so is an isomorphism.
\end{proof}

Put $C=\varphi^{-1}(0)$. Since $h^3=B(F)$, $(C_{\kk})_{\mathrm{red}}$ is the union of the six lines with directions in $\mathcal B(\kk)$. This excludes \eqref{eq:normal-open}, since integral morphisms have zero-dimensional fibres. Projectivisation gives the upper square of the commutative diagram
\[
\begin{tikzcd}[column sep=large,row sep=1.6em]
 \mathcal A_x\sm C \arrow[r,"\varphi"] \arrow[d]
   & \mathcal A_a\sm\{0\} \arrow[d]\\
 \mathcal P_x\sm\mathcal B \arrow[r,"{[\varphi]}"] \arrow[d,"\theta\beta^{-1}"',"\sim"]
   & \mathcal P_a \arrow[d,equal]\\
 \mathcal S\sm\theta(E) \arrow[r,"\pi"']
   & \mathcal P_a .
\end{tikzcd}
\]
Here $\theta\beta^{-1}([v])=[F(v):h(v)]$.

\begin{theorem}[Geometric DEC for the projective triple cover]\label{thm:cubic-certificate}
The projection $\pi:\mathcal S\to\mathcal P_a$ is a finite generically \'etale difference cover of degree three. For $m\geq1$ it satisfies $\DEC{\kk_m}$ if and only if $m$ is odd. At every odd level $\pi_m$ is bijective.
\end{theorem}
\begin{proof}
On each standard affine chart of $P_a$ the equation $w^3=B$ gives a finite flat cover of degree three, \'etale off $B=0$. Both varieties are smooth and geometrically integral, and the operators are automorphisms, so $\pi$ is $\sigma$-separable. By Lemma~\ref{lem:normal-open}, $\pi$ identifies $S$ with the normalisation of $P_a$ in $k(S)$.

Over $\kk$ the kernel pair is the union of the graphs of
\[
 d_\lambda:(a:b:c:w)\longmapsto(a:b:c:\lambda w),
 \qquad \lambda\in\muThree(\kk).
\]
Indeed these graphs give all pairs over the generic point, hence all components by Lemma~\ref{lem:components}. They meet along the diagonal of the ramification curve $w=0$. Since $\rho_S$ commutes with each $d_\lambda$, a graph is fixed at level $m$ precisely when $\lambda^{q^m}=\lambda$. Thus only the diagonal is fixed for odd $m$, and all three graphs are fixed for even $m$. Corollary~\ref{cor:geometric-fibre-DEC} gives the assertion, including over the branch cubic.
\end{proof}

\begin{proposition}[Bijectivity of the full cubic map]\label{prop:cubic-boundary}
Under \eqref{eq:cubic-identities} and the smoothness and six-point hypotheses, $\varphi_m:\mathcal A_m\to\mathcal A_m$ is bijective precisely for odd $m$.
\end{proposition}
\begin{proof}
For even $m$, $\zeta\in\FF_{q^m}$ and $F(1,1,1)=F(\zeta,\zeta,\zeta)$. Let $m$ be odd. By Proposition~\ref{prop:cubic-presentation}, Theorem~\ref{thm:cubic-certificate} and \eqref{eq:projective-point-comparison},
\[
 \#(\mathcal P_x)_m=\#(\mathcal P_a)_m=\#\mathcal S_m=\#\mathcal T_m
 =\#(\mathcal P_x)_m+q^m\#\mathcal B_m.
\]
Thus $\mathcal B_m=\varnothing$. Since $\beta(E)=\mathcal B$, also $E_m=\varnothing$ and the isomorphism off $\mathcal B$ gives a bijection $\beta_m$. As $\theta$ is a difference isomorphism, $\theta(E)_m=\theta_m(E_m)=\varnothing$. Hence $(\mathcal S\sm\theta(E))_m=\mathcal S_m$ and the lower arrow of the comparison diagram induces the full bijection $\pi_m$.

Any nonzero $v\in C_m$ would give $[v]\in\mathcal B_m$. Thus $\varphi_m^{-1}(0)=C_m=\{0\}$ and the diagram at level $m$ becomes
\[
\begin{tikzcd}[column sep=large]
 \mathcal A_m\sm\{0\} \arrow[rr,"\varphi_m"] \arrow[d]
    && \mathcal A_m\sm\{0\} \arrow[d]\\
 (\mathcal P_x)_m \arrow[r,"\theta_m\beta_m^{-1}","\sim"']
    & \mathcal S_m \arrow[r,"\pi_m","\sim"'] & (\mathcal P_a)_m .
\end{tikzcd}
\]
The bottom composite is the bijection $[\varphi]_m$ of directions. On each line $\FF_{q^m}v$ the map $tv\mapsto t^3F(v)$ is bijective onto $\FF_{q^m}F(v)$ since cubing permutes $\FF_{q^m}$.
\end{proof}

\subsection{Polynomial families}
The translation into a one-variable polynomial is the bijection
\begin{equation}\label{eq:cyclic-specialization}
 \iota_m:\FF_{q^{3m}}\xrightarrow{\sim}\mathcal A_m,
                 \qquad u\longmapsto(u,u^{q^m},u^{q^{2m}}).
\end{equation}
It follows from the coordinate equations $y=x^{q^m}$, $z=y^{q^m}$, $x=z^{q^m}$. Under this bijection,
\begin{equation}\label{eq:cyclic-PP-translation}
          \iota_m^{-1}\varphi_m\iota_m(u)=F_0(u,u^{q^m},u^{q^{2m}}).
\end{equation}
Thus under the hypotheses of Proposition~\ref{prop:cubic-boundary}, this polynomial permutes $\FF_{q^{3m}}$ precisely for odd $m$.

\begin{example}[Parametrised quadrinomials]\label{ex:parameter-quadrinomial}
Let $k=\FF_q$, with $q$ odd and $q\equiv2\pmod3$, and let $t\in k\sm\{0,-1\}$. The difference endomorphism $\varphi_t:\mathcal A\to\mathcal A$ is defined by
\[
           \varphi_t^\#(a)=(x+t\sigma x)^3-(1+t^3)(\sigma x)^3
\]
and its two cyclic images. The full map $(\varphi_t)_n$ is bijective precisely for odd $n$. Its level-one specialization under \eqref{eq:cyclic-PP-translation} is the permutation polynomial
\begin{equation}\label{eq:parameter-PP}
 \begin{aligned}
 P_{q,t}(X)&=(X+tX^q)^3-(1+t^3)X^{3q}\\
           &=X^3+3tX^{q+2}+3t^2X^{2q+1}-X^{3q}
 \end{aligned}
\end{equation}
on $\FF_{q^3}$.
\end{example}
\begin{proof}
Put $d=1+t^3$ and
\[
 \begin{aligned}
 g_t(x,y)&=(x+ty)^3-dy^3,&
 F_t&=(g_t(x,y),g_t(y,z),g_t(z,x)),\\
 h_t&=xy^2+yz^2+zx^2+3txyz,&
 B_t(a,b,c)&=\frac{(a+b+c)^3+27t^3abc}{27t^3d}.
 \end{aligned}
\]
Expansion gives $h_t^3=B_t(F_t)$. At a projective zero of $\nabla B_t$ the three gradient equations give $ab=bc=ca$. A zero coordinate forces all three to vanish, and $a=b=c\ne0$ forces $d=0$. Thus $B_t=0$ is smooth.

Choose $s\in k$ with $s^3=d$. The simple roots $\alpha_i=s\zeta^i-t$ of $g_t(T,1)$ have product one. None has cube one, since $g_t(\alpha_i,1)=0$ would then give $3t\alpha_i(\alpha_i+t)=0$, contrary to $ts\ne0$. At a common projective zero of the $F_i$ all coordinates are nonzero. The successive ratios $x/y,y/z,z/x$ form a product-one triple of roots, hence a permutation $(\alpha_i,\alpha_j,\alpha_r)$ of the three roots. Conversely each permutation gives a base point, since $h_t^3=B_t(F_t)$. The first two equations have simple roots in the independent ratio coordinates, so the six points
\begin{equation}\label{eq:parameter-base}
       b_{ij}=(\alpha_i\alpha_j:\alpha_j:1),\qquad \{i,j,r\}=\{0,1,2\},
\end{equation}
are reduced. Proposition~\ref{prop:cubic-boundary} gives the assertion, with \eqref{eq:parameter-PP} obtained from \eqref{eq:cyclic-PP-translation} at level one.
\end{proof}

For a uniform family, fix a prime $\ell\geq5$, $\ell\equiv2\pmod3$, and put
\[
 \begin{gathered}
 R=\FF_\ell[t,t^{-1},(1+t^3)^{-1}],\qquad
 T_{\mathrm{par}}=\Spec(R,\operatorname{id}),\\
 \mathcal A_R=\Spec(R[x,y,z],\sigma),
 \end{gathered}
\]
where $\sigma(t)=t$ and $\sigma(x,y,z)=(y,z,x)$. The coordinate assignments $t\mapsto t$ and \eqref{eq:cyclic-difference-map} with $F_0=(x+ty)^3-(1+t^3)y^3$ define a difference $T_{\mathrm{par}}$-endomorphism $\Phi_R:\mathcal A_R\to\mathcal A_R$. The scheme $\mathcal A_R$ is normal and geometrically integral over $\FF_\ell$, of finite $\sigma$-type and total dimension four. The level-$m$ fibres are indexed by $t_0\in\FF_{\ell^m}$ with $t_0(1+t_0^3)\ne0$. For odd $m$ each fibre map is the level-one permutation \eqref{eq:parameter-PP} over $\FF_{\ell^m}$. For even $m$ the points $(1,1,1)$ and $\zeta(1,1,1)$ collide in the fibre $t_0=1$. Hence $\Phi_R$ bijects precisely the odd levels.

\begin{corollary}[Reversal of the member $t=3$]\label{ex:cubic-quadrinomial}
Over $k=\FF_5$, let $g(x,y)=x(x-y)^2-y^3$ and let $\varphi_g$ be the difference endomorphism with first coordinate $g(x,\sigma x)$. Its resolved projective triple cover is isomorphic to that of $\varphi_3$ with source and target operators reversed. The level-$m$ specialization
\begin{equation}\label{eq:quad-PP}
                 P_{5^m}(X)=X^3-2X^{5^m+2}+X^{2\cdot5^m+1}-X^{3\cdot5^m}
\end{equation}
permutes $\FF_{5^{3m}}$ precisely when $m$ is odd.
\end{corollary}
\begin{proof}
Put $A=\AA^3_k$, $R(x,y,z)=(x,z,y)$ and $J(a,b,c)=(-c,-b,-a)$. Both involutions conjugate $\rho$ to $\rho^{-1}$. The identity $g(x,y)=-g_3(y,x)$ and its cyclic translates give
\[
\begin{tikzcd}[column sep=large]
 (A,\rho)\arrow[r,"\varphi_g"]\arrow[d,"R"'] &
 (A,\rho)\arrow[d,"J"]\\
 (A,\rho^{-1})\arrow[r,"\varphi_3"'] & (A,\rho^{-1}).
\end{tikzcd}
\]
Put $h_g=h_3\circ R$ and $B_g=B_3\circ J$. Both are cyclically invariant and $B_g(F_g)=h_g^3$, where $F_g$ is the triple of cyclic translates of $g$. The map $R$ identifies the six reduced centres and $J$ identifies the smooth branch cubics. The isomorphism of covers is $[a:b:c:w]\mapsto[-c:-b:-a:w]$ with the operators on the second cover reversed. Proposition~\ref{prop:cubic-boundary} and \eqref{eq:cyclic-PP-translation} give the assertion.
\end{proof}

\begin{example}[A cyclic pentanomial endomorphism]\label{ex:cubic-pentanomial}
Over $k=\FF_5$, let $\varphi_T:\mathcal A\to\mathcal A$ be the difference endomorphism
\[
 \varphi_T^\#(a)=x^3-x^2\sigma x-(\sigma x)^3
                      +x^2\sigma^2x+2(\sigma x)(\sigma^2x)^2
\]
and its two cyclic images. The full map $(\varphi_T)_m$ is bijective precisely for odd $m$. Its specialization under \eqref{eq:cyclic-PP-translation} is
\begin{equation}\label{eq:penta-PP}
             T_{5^m}(X)=X^3-X^{5^m+2}-X^{3\cdot5^m}+X^{5^{2m}+2}+2X^{2\cdot5^{2m}+5^m}.
\end{equation}
\end{example}
\begin{proof}
Put
\[
 \begin{aligned}
 g(x,y,z)&=x^3-x^2y-y^3+x^2z+2yz^2,\\
 F&=(g(x,y,z),g(y,z,x),g(z,x,y)),\\
 h&=x^3+y^3+z^3+x^2y+y^2z+z^2x+xyz,\\
 B(a,b,c)&=2(a^3+b^3+c^3)+a^2b+b^2c+c^2a+2abc.
 \end{aligned}
\]
Expansion gives $h^3=B(F)$. The gradient ideal of $B$ contains $(a,b,c)^4$, so the plane cubic is smooth.

On $z=0$ the forms $F_1=y^2(y+x)$ and $F_2=x(-x^2+2y^2)$ have no common projective zero. In the chart $z=1$ put
\[
 H_6(v)=v^6-2v^5-v^3-2v^2-v+1,\qquad
 \alpha(v)=-v^5+2v^4-v^3-v^2+v+2.
\]
The equality of ideals
\begin{equation}\label{eq:penta-base-ideal}
 (F_0(u,v,1),F_1(u,v,1),F_2(u,v,1),h(u,v,1))=(u-\alpha(v),H_6(v))
\end{equation}
and $\gcd(H_6,H_6')=1$ give six reduced points $(\alpha(\xi):\xi:1)$ indexed by the roots of $H_6$. Apply Proposition~\ref{prop:cubic-boundary} and \eqref{eq:cyclic-PP-translation}.
\end{proof}

\subsection{Inequivalence of the permutation families}\label{s:inequivalence}

Let $k=\FF_q$ and $L=\FF_{q^3}$. Two maps $P,T:L\to L$ are \emph{$k$-extended-affine equivalent} if
\[
 T=A_1\circ P\circ A_2+A_3
\]
for $k$-affine maps $A_i:L\to L$ with $A_1,A_2$ invertible.

\begin{proposition}\label{prop:EA-inequivalence}
Let $q$ be an odd power of $5$. For every $t\in k\sm\{0,-1\}$, the permutations $P_{q,t}$ and $T_q$ of $L$ are $k$-extended-affine inequivalent.
\end{proposition}
\begin{proof}
Suppose such an equivalence holds. Write $F_t,F_T$ for the cubic maps of Examples~\ref{ex:parameter-quadrinomial} and~\ref{ex:cubic-pentanomial}, and $h_t,h_T$ for the corresponding forms in \eqref{eq:cubic-identities}. After extension of scalars from $\FF_5$ to $k$ for $F_T$, both permutations occur at level one in \eqref{eq:cyclic-PP-translation}.

Choose a $k$-basis $(b_1,b_2,b_3)$ of $L$ with Moore matrix $M$ as in Lemma~\ref{lem:frobenius-descent}. Since $Mv=\iota_1(\sum_j b_jv_j)$ for $v\in k^3$, the coordinate maps are $M^{-1}F_tM$ and $M^{-1}F_TM$, defined over $k$ by $M^{(q)}=\rho M$ and cyclic equivariance. As $3<q$, equality on $k^3$ gives a polynomial identity. Taking cubic parts and conjugating by $M$ gives
\[
 F_T=V_1\circ F_t\circ V_2,\qquad V_i=MU_iM^{-1}\in\mathrm{GL}_3(L),
\]
where $U_i$ is the linear part of $A_i$ for $i=1,2$.

Direct differentiation gives
\[
 \det DF_t=27t(1+t^3)h_t^2,\qquad \det DF_T=h_T^2.
\]
Since $q\equiv2\pmod3$, cubing permutes $k$, so $t^3=-1$ only for $t=-1$. Thus $27t(1+t^3)\ne0$ in characteristic five for $t\notin\{0,-1\}$. By the chain rule and unique factorisation, $h_T$ is proportional to $h_t\circ V_2$. The Hessian determinant $H(h)=\det(\partial_i\partial_j h)$ satisfies
\[
 H(h\circ V)=(\det V)^2 H(h)\circ V.
\]
Thus $H(h_T)$ and $H(h_t)$ have the same number of distinct linear factors over $L$. In characteristic five,
\[
 \begin{aligned}
 H(h_T)&=(x+y+z)\bigl((x-z)^2-(x-z)(y-z)+(y-z)^2\bigr),\\
 H(h_t)(1,0,-1)&=2t^2.
 \end{aligned}
\]
The binary quadratic in $x-z,y-z$ has discriminant $-3=2$, a nonsquare in $L$ since $[L:\FF_5]$ is odd. Thus $H(h_T)$, and hence $H(h_t)$, has a unique $L$-linear factor up to scalars. As $H(h_t)$ is cyclically invariant, rotation multiplies this factor by a cube root of unity. Since $\muThree(L)=\{1\}$, the factor is proportional to $x+y+z$, contrary to $H(h_t)(1,0,-1)\ne0$.
\end{proof}

\subsection{Comparison with classical permutation polynomials}\label{s:classical-PP-comparison}

We compare $P_{q,t}$ and $T_q$ with the nine families over $L=\FF_{q^3}$ in \cite[Table~1]{WangZhangBartoliWang}, including four families of quadrinomials and one of pentanomials. 

Put $N=q^3-1$. Two polynomials $P,G\in L[X]$ are \emph{quasi-multiplicatively equivalent} if
\[
 P(X)\equiv aG(bX^r)\pmod{X^{q^3}-X},\qquad a,b\in L^\times,\quad r\geq1,\quad \gcd(r,N)=1.
\]
The \emph{support} of $G$ on $L^\times$ consists of the exponents with nonzero coefficient after reduction modulo $X^N-1$. Write $O(d)$ for the orbit of $d$ under multiplication by $q$ modulo $N$. The substitution multiplies the support by $r$. Since this permutation commutes with multiplication by $q$, the number of orbits meeting the support is invariant.

In all nine families the support lies in $O(1)\cup O(q^2+q-1)$, where
\[
 O(1)=\{1,q,q^2\},\qquad O(q^2+q-1)=\{q^2+q-1,q^2-q+1,q^3-q^2+q\}.
\]
For $P_{q,t}$ in \eqref{eq:parameter-PP} and $T_q$ in \eqref{eq:penta-PP}, in their respective ranges, the support meets precisely
\[
 O(3),\qquad O(q+2),\qquad O(2q+1).
\]
Indeed $3q\in O(3)$ and $q^2+2,\,2q^2+q\in O(2q+1)$. The three orbits are distinct since multiplication by $q$ cyclically permutes the three base-$q$ digits and $q\geq5$. Thus neither $P_{q,t}$ nor $T_q$ is quasi-multiplicatively equivalent to a member of any of the nine families.

At level one the passage from a bijection on directions to a permutation of $L$ in Proposition~\ref{prop:cubic-boundary} is an instance of the criterion of Akbary, Ghioca and Wang \cite[Lemma~1.2]{AkbaryGhiocaWang} applied to projectivisation $L^\times\to L^\times/k^\times$. More precisely, it is the homogeneous cubic case of the construction of Lin and Wang \cite[Theorem~3.2]{LinWang} with $n=r=3$ (cf.~\cite{QuLi}). The requisite bijection on directions follows from geometric DEC for the triple cover $\pi$ (Theorem~\ref{thm:cubic-certificate}) and the absence of level-one base points.

\begin{proposition}\label{prop:lin-wang-comparison}
For $n=3$ consider the projective permutations underlying Theorems~3.6 and~3.10 and the one displayed immediately before Proposition~3.12 in the \href{https://arxiv.org/pdf/2501.11775v2}{preprint} of Lin and Wang \cite{LinWang}. Neither $P_{q,t}$ nor $T_q$ induces a permutation of $\PP^2(k)$ equivalent to any of these under independent projective linear changes of source and target coordinates.
\end{proposition}
\begin{proof}
For a permutation $g$ of $\PP^2(k)$ let $\nu(g)$ count the $k$-lines $\ell$ for which $g(\ell(k))$ contains four collinear points. This number is invariant under the indicated changes of coordinates.

For $c\in k$ put $U_c=\{(c:y:1):y\in k^\times\}$ on the line $\ell_c=\{x_0=cx_2\}$. In the respective bases of Lin and Wang,
\[
 g_{\mathrm{LW}}(c:y:1)=(\eta(c):\eta(y):1)\qquad(y\ne0),
\]
where $\eta=H_2$ in the first case by their equation~(27), and $\eta=\mathrm{id}_k$ in the other two by their Proposition~3.9 and the display preceding Proposition~3.12. Thus $g_{\mathrm{LW}}(U_c)$ consists of $q-1\geq4$ points on $a_0=\eta(c)a_2$. The $q$ distinct lines $\ell_c$ give $\nu(g_{\mathrm{LW}})\geq q$.

For either cubic map $F$ let $M$ be the Moore matrix of Lemma~\ref{lem:frobenius-descent} at level one and put $g=[M^{-1}FM]$. By that lemma and the proof of Proposition~\ref{prop:cubic-boundary}, $\Frob_q$ permutes the six centres $\mathcal B'=M^{-1}\mathcal B(\kk)$ without fixed points.

Let $\ell$ be counted by $\nu(g)$ and $D$ a line containing four points of $g(\ell(k))$. Since $[\varphi]$ is dominant, the equation of $MD$ pulls back by $F$ to a nonzero cubic. It vanishes at four distinct points of $M\ell$, hence contains $M\ell$ as a component.

Write $H$ for the pullback to $T_{\kk}$ of the class of a line. If $\ell$ missed $\mathcal B'$, the residual conic $Q$ would pass through all six centres of $\mathcal B$. Thus $\beta^*Q-E$ would be a nonzero effective divisor of class $2H-E$, contrary to the ampleness of $3H-E$ (Proposition~\ref{prop:cubic-presentation}), since
\[
 (3H-E)\cdot(2H-E)=6-6=0.
\]

Thus $\ell$ contains a centre $b$ and, being defined over $k$, also the distinct centre $\Frob_q(b)$. Two distinct $k$-lines meet in a $k$-point and hence share no centre. Consequently
\[
 \nu(g)\leq 6/2=3<q\leq\nu(g_{\mathrm{LW}}).\qedhere
\]
\end{proof}

To our knowledge the families \eqref{eq:parameter-PP} and \eqref{eq:penta-PP} have not previously been recorded in their stated ranges.

\section{Declaration of generative AI and AI-assisted technologies in the manuscript preparation process.}

The authors used OpenAI’s ChatGPT and Codex to assist with:
\begin{itemize}
\item the application of the difference exceptionality criterion to known examples in Section~\ref{s:trinomial-covers};
\item the search for new examples of difference exceptional morphisms in Section~\ref{s:cyclic-covers};
\item the preparation of computational certificates for Sections~\ref{s:trinomial-covers} and~\ref{s:cyclic-covers}.
\end{itemize}
Indeed, the polynomial identities and computational assertions of Sections~\ref{s:trinomial-covers} and~\ref{s:cyclic-covers} are independently reproducible using the accompanying SageMath code.

We also used Codex for the verification of mathematical arguments, and for the review of the literature.  

The authors have critically reviewed and verified the resulting material and assume full responsibility for the mathematical content and conclusions of the article.

\end{document}